\documentclass[10pt,a4paper]{amsart}
\usepackage{tikz-cd}

\usepackage{fontspec}
\usepackage{mathtools}
\usepackage{amsthm}
\usepackage{unicode-math}

\usepackage{microtype}
\usepackage{keytheorems}

\newkeytheorem{theorem}[parent=section]
\newkeytheorem{lemma,corollary,proposition}[sibling=theorem]
\newkeytheorem{definition,example,problem,remark,question,conjecture}[sibling=theorem, style=definition]
\newkeytheorem{standingassumption}[
  name=Standing Assumption,
  style=definition,
  numbered=false
]

\usepackage[hidelinks]{hyperref}
\newcommand{\namedref}[2]{\hyperref[#2]{#1~\ref*{#2}}}
\usepackage{xurl}

\usepackage{csquotes}
\usepackage[
    backend=biber,
    style=numeric,
    giveninits=true,
    date=year,
    sorting=nyt
]{biblatex}
\DeclareNameAlias{default}{family-given}
\renewbibmacro{in:}{}
\AtBeginBibliography{\small}
\newcommand{\citeauthoryear}[1]{\citeauthor{#1} \citeyear{#1}}
\AtEveryBibitem{%
  \clearfield{isbn}%
}

\usepackage{xcolor}
\usepackage{enumitem}

\DeclareMathOperator{\im}{im}
\DeclareMathOperator{\Sym}{Sym}
\DeclareMathOperator{\rank}{rk}

\DeclareMathOperator{\sat}{sat}
\DeclareMathOperator{\Int}{int}
\DeclareMathOperator{\Ann}{Ann}

\newcommand{\tf}{\mathrm{tf}}

\newcommand{\ab}{\mathrm{ab}}
\AtBeginDocument{\let\phi\varphi}
\AtBeginDocument{%
  \let\stixwidehat\widehat
  \let\stixwidetilde\widetilde

  \renewcommand{\hat}[1]{%
    \ifstrequal{#1}{L}
      {\mathord{%
        \mkern-1.5mu
        \stixwidehat{\mkern1.5mu L\mkern1.5mu}%
        \mkern-1.5mu
      }}%
      {\ifstrequal{#1}{g}
        {\mathord{%
          \mkern-1.2mu
          \stixwidehat{\mkern1.2mu g\mkern1.2mu}%
          \mkern-1.2mu
        }}%
        {\stixwidehat{#1}}%
      }%
  }

  \renewcommand{\tilde}[1]{%
    \ifstrequal{#1}{\gamma}
      {\mathord{%
        \mkern-1.2mu
        \stixwidetilde{\mkern1.2mu\gamma\mkern1.2mu}%
        \mkern-1.2mu
      }}%
      {\stixwidetilde{#1}}%
  }
}

\makeatletter

\newcommand{\lowerBoverline@}[2]{%
  \stixoverline{%
    \vphantom{\raisebox{-0.5pt}{$#1#2$}}%
    \smash{#2}%
  }%
}

\AtBeginDocument{%
  \let\stixoverline\overline
  \renewcommand{\overline}[1]{%
    \ifstrequal{#1}{B}
      {\mathpalette\lowerBoverline@{B}}%
      {\stixoverline{#1}}%
  }%

  \let\bar\overline
}

\makeatother

\title{Refined Lattices, Alternating Forms, and Cohomology Rings of 4-Manifolds}

\author{Paawan Jethva}
\curraddr{University of Regensburg, 93040 Regensburg, Germany}
\email{Paawan.Jethva@mathematik.uni-regensburg.de}
\address{School of Mathematical Sciences, Adelaide University, Adelaide, Australia}

\begin{document}

\begin{abstract}
    We introduce a new algebraic structure called a \emph{refined lattice} and show that the torsion-free cohomology ring of a $4$-manifold reduces to such a structure. We then show that every \emph{isotropically refined lattice}, corresponding to cohomology rings with vanishing fourfold cup product in degree $1$, is realisable by a topological $4$-manifold, and give sufficient conditions for a smooth realisation. This may be viewed as an extension of M. Freedman's work on realising unimodular lattices by simply connected $4$-manifolds. Conversely, we show that any fourfold product in degree $1$ is realisable by a smooth $4$-manifold, and in fact, the proof generalises to all dimensions $n \geq 3$. For $n = 3$, this yields a new proof of a theorem of D. Sullivan.
\end{abstract}

\maketitle
\section{Introduction}

The (integral) cohomology ring is a powerful topological invariant of (connected, closed, oriented) $4$-manifolds. Freedman~\cite{Freedman_1982} classified simply connected $4$-manifolds via this invariant (together with the Kirby--Siebenmann invariant). On the other hand, Donaldson~\cite{donaldson_1987} gave strong constraints on it if the manifold is smooth (and not necessarily simply connected).

Both Freedman and Donaldson's results are more specifically about the degree $2$ data of the cohomology ring---the intersection lattice of a $4$-manifold. This helps explain why so much attention has been paid to the degree~$2$ data, even in the non-simply-connected case. In that case, however, the first cohomology group need not vanish. As we shall see, it takes little more to describe the full cohomology ring (once we quotient out torsion). Namely, it suffices to keep track of this group and the cup products of its elements, and this extra data allows us to detect phenomena invisible to the intersection lattice alone.

This paper is based primarily on my MPhil thesis~\cite{jethva_2026} and gives a condensed account of its main realisation results over $\mathbb Z$.

Let us begin by examining the story in dimension $3$ for inspiration.

\subsection{Alternating Form of a 3-Manifold}
For a connected, closed, oriented $3$-manifold $M$, we have $H^0(M) \cong \mathbb Z$ by connectedness, and evaluation on the fundamental class $[M]$ identifies $H^3(M)$ with $\mathbb Z$. The first cohomology group never possesses torsion, but the second may. If we quotient out torsion, however, then Poincaré duality tells us that the intersection pairing
\begin{align*}
    H^1(M) \times H_\tf^2(M) &\to \mathbb Z,\\
    (a,b) &\mapsto \langle a \smile b, [M]\rangle,
\end{align*}
is a perfect pairing. That is, $H_\tf^2(M) \cong (H^1(M))^*$. Thus, the only undetermined cup product is \[\mu\colon H^1(M) \times H^1(M) \to H_\tf^2(M) \cong (H^1(M))^*.\] By evaluation, this is equivalent to the product
\begin{align*}
    \tilde \mu\colon H^1(M) \times H^1(M) \times H^1(M) &\to \mathbb Z,\\
    (a,b,c) &\mapsto \langle a \smile b \smile c, [M]\rangle.
\end{align*}
By graded commutativity, this product is alternating, and we may write \[\tilde \mu\colon \bigwedge\nolimits^3 H^1(M) \to \mathbb Z.\]
Hence, we have observed the following.
\begin{proposition}
    Let $M$ be a connected, closed, oriented $3$-manifold. The alternating trilinear form $\tilde\mu(a,b,c)=\langle a\smile b\smile c,[M]\rangle$ on $H^1(M)$ determines the torsion-free cohomology ring $H^*_\tf(M)$ up to graded ring isomorphism preserving evaluation on the fundamental class.
\end{proposition}

This poses the following natural question.
\begin{question}
    When is an alternating trilinear form $\phi\colon \bigwedge^3 H^1(M) \to \mathbb Z$ realised by a connected, closed, oriented $3$-manifold?
\end{question}

Sullivan \cite{sullivan_1975} gave a complete answer.
\begin{theorem}[\citeauthoryear{sullivan_1975} \cite{sullivan_1975}]\label{thm:Sullivan}
    Every alternating trilinear form $\phi\colon \bigwedge^3 H \to \mathbb Z$ on a free abelian group $H$ of finite rank is realised as the threefold cup product in degree $1$ of a connected, closed, oriented $3$-manifold.
\end{theorem}

\subsection{Refined Lattices}
We shall follow the same procedure to determine the data of the torsion-free cohomology ring $H^*_\tf(M)$ for a connected, closed, oriented $4$-manifold $M$. Once again, $H^0(M) \cong H^4(M) \cong \mathbb Z$ and $H^1(M)$ is torsion-free. However, $H^2(M)$ and $H^3(M)$ may contain torsion. Modulo torsion, we use Poincaré duality to obtain $H_\tf^3(M) \cong (H^1(M))^*$ and a symmetric unimodular bilinear form \[\langle,\rangle\colon \Sym^2 H_\tf^2(M) \to \mathbb Z,\]
namely, the \emph{intersection form} of $M$. The pair $(H_\tf^2(M), \langle,\rangle)$ is a \textit{unimodular lattice} called the \textit{intersection lattice} of $M$.

\begin{definition}
    A \emph{lattice} is a pair $(L,\langle,\rangle)$, where $L$ is a free abelian group of finite rank and $\langle,\rangle\colon \Sym^2L \to \mathbb Z$ is a symmetric bilinear form. We say it is \emph{unimodular} if the induced map $L \to L^*$ given by $x \mapsto \langle x, -\rangle$ is an isomorphism.
\end{definition}
\begin{definition}
    For a connected, closed, oriented $4$-manifold, the \emph{intersection lattice} of $X$ is $H^2_\tf(X)$ equipped with the intersection form.
\end{definition}

Continuing to quotient out torsion, the only remaining cup products are
\begin{align*}
    \mu\colon & H^1(M) \times H^1(M) \to H_\tf^2(M) \cong (H_\tf^2(M))^*,\text{ and}\\
    \lambda\colon & H^1(M) \times H^2(M) \to H_\tf^3(M) \cong (H^1(M))^*.
\end{align*}
By evaluation, these products are equivalent to the triple products
\begin{align*}
    \tilde \mu, \tilde \lambda\colon H^1(M) \times H^1(M) \times H_\tf^2(M) \to \mathbb Z,
\end{align*}
and associativity ensures $\tilde \mu = \tilde \lambda$. That is, $\mu$ and $\lambda$ yield the same data. The bilinear map $\mu$ is more convenient to work with as both factors of the domain are equal, and the grading dictates it must be alternating.

Finally, associativity gives the compatibility condition of the fourfold product \[\langle \mu,\mu\rangle\colon \prod\nolimits^4 H^1(M) \to \mathbb Z,\] being alternating.

We shall collate this data into an algebraic structure and call it a \textit{refined lattice}. The idea is that $\mu$ refines the bilinear form $\langle,\rangle$ to a $4$-form $\langle \mu,\mu\rangle$.
\begin{definition}
    A \emph{refined lattice} is a quadruple $(L,\langle,\rangle,H,\mu)$, where:
    \begin{itemize}
        \item $(L,\langle,\rangle)$ is a unimodular lattice,
        \item $H$ is a free abelian group of finite rank, and
        \item $\mu\colon \bigwedge^2 H \to L$ is an alternating bilinear map such that $\langle \mu, \mu \rangle$ is an alternating $4$-form.
    \end{itemize}
    We call $(H,\mu)$ the \emph{refinement} of $L$ and $\langle \mu,\mu \rangle$ the \emph{fourfold product}.
\end{definition}

The following result follows by a simple check.
\begin{proposition}
    Let $X$ be a connected, closed, oriented $4$-manifold. The torsion-free cohomology ring $H^*_\tf(X)$, together with the identification $H^4(X)\cong\mathbb Z$ given by evaluation on $[X]$, determines a refined lattice $(L,\langle,\rangle,H,\mu)$, where
    \begin{itemize}
        \item $L=H^2_\tf(X)$ with intersection form $\langle x,y\rangle=\langle x\smile y,[X]\rangle$,
        \item $H=H^1(X)$, and
        \item $\mu\colon\bigwedge^2 H\to L$ is induced by cup product.
    \end{itemize}
    Conversely, this refined lattice determines $H^*_\tf(X)$ up to graded ring isomorphism preserving evaluation on the fundamental class.
\end{proposition}

The following example shows that the refined lattice sees more than the intersection lattice alone.
\begin{example}
    The manifolds $S^2\times T^2$ and $(S^2\times S^2)\#(S^1\times S^3)\#(S^1\times S^3)$ have isomorphic intersection lattices and both have first cohomology $\mathbb Z^2$. In the first manifold, the cup product of the two standard generators from $T^2$ is Poincaré dual to $S^2\times\{p\}$. In the second, the two generators come from different summands, so their cup product vanishes by the connected sum formula recalled in \namedref{Proposition}{prop:connected sum}.
\end{example}

The refined lattice determines the Euler characteristic and signature, both of which vanish in the preceding example. We may thus view the following question as a refinement of the geography problem for $4$-manifolds.

\begin{question}\label{q:realising refined lattices}
    When is a refined lattice $(L,\langle,\rangle,H,\mu)$ realised by a connected, closed, oriented $4$-manifold?
\end{question}

\subsection{Main Results}
The complexity of a refined lattice $(L,\langle,\rangle,H,\mu)$ lies
chiefly in the fourfold product $\langle\mu,\mu\rangle$, where the two
products interact. Our first result is obtained when this complexity disappears. Namely, observe that the fourfold product $\langle \mu,\mu\rangle$ vanishes if and only if $\im \mu \subseteq L$ is an \emph{isotropic sublattice}.

\begin{definition}
    Let $(L,\langle, \rangle)$ be a lattice. A subgroup $E \subseteq L$ equipped with the restricted form $\langle,\rangle|_E\colon\allowbreak \Sym^2 E \to \mathbb Z$ is called a \emph{sublattice}. It is \emph{isotropic} if $\langle,\rangle|_E = 0$.
\end{definition}
\begin{definition}
    An \emph{isotropically refined lattice} is a refined lattice $(L,\langle,\rangle,H,\mu)$ such that $\im \mu \subseteq L$ is an isotropic sublattice.
\end{definition}

\begin{theorem}[store={main realising isotropically refined lattices}]\label{thm:realising isotropically refined lattices}
    Every isotropically refined lattice is realised by a connected, closed, oriented, topological $4$-manifold.
\end{theorem}

This can be upgraded to a smooth result under additional (technical) hypotheses.
\begin{definition}
    The \emph{saturation} of a sublattice $E \subseteq L$ is \[\sat E \coloneq \{x \in L \mid nx \in E \text{ for } n \in \mathbb Z\setminus \{0\}\},\] which is the smallest primitive sublattice of $L$ containing $E$.
\end{definition}

One can easily check that if $E \subseteq L$ is a primitive isotropic sublattice of a unimodular lattice and $E^\perp$ is the orthogonal complement with respect to the bilinear form on $L$, then the quotient $N = E^\perp / E$, equipped with the induced bilinear form, is also a unimodular lattice.
\begin{theorem}[store={main smoothly realising isotropically refined lattices}]\label{thm:smoothly realising isotropically refined lattices}
    Let $(L,\langle,\rangle,H,\mu)$ be an isotropically refined lattice, $E = \sat \im \mu$, and $N = E^\perp /E$. The refined lattice $(L,\langle,\rangle,H,\mu)$ is realised by a connected, closed, oriented, smooth $4$-manifold if the lattice
    \begin{enumerate}[label = (\alph*)]
        \item $N \cong p(1) \oplus q(-1)$ with $p,q \geq 0$; or
        \item $N \cong aU \oplus bE_8$ with $a \geq |b|$, where $U$ is the hyperbolic lattice. For $b<0$, we write $bE_8$ for the orthogonal sum of $|b|$ copies of $-E_8$.
    \end{enumerate}
\end{theorem}

On the other hand, we may forget everything but the fourfold product. The proof uses nothing special about dimension $4$ and easily generalises to all dimensions $n \geq 3$ (after a small supplementary argument in dimension $3$).

\begin{definition}[Alternating form of a manifold]
    The \emph{alternating form} of a connected, closed, oriented $n$-manifold $X$ is \begin{align*}
        \phi_X\colon \bigwedge\nolimits^n H^1(X) &\to \mathbb Z,\\
        (a_1,\dots,a_n) &\mapsto \langle a_1 \smile \cdots \smile a_n, [X] \rangle.
    \end{align*}
\end{definition}

\begin{theorem}[store={main smoothly realising alternating forms}]\label{thm:smoothly realising alternating forms}
    For $n \geq 3$, every alternating $n$-form $\phi\colon \bigwedge^n H \to \mathbb Z$ on a free abelian group $H$ of finite rank is realised by a connected, closed, oriented, smooth $n$-manifold.
\end{theorem}
For $n = 3$, this recovers Sullivan's theorem (\ref{thm:Sullivan}).

The bound $n\geq 3$ is sharp. In dimension $2$, the cup product on $H^1$ is a unimodular alternating pairing, while in dimension $1$ the only possibility is the form $H^1(S^1)\to\mathbb Z$ given by evaluation on $[S^1]$.

This means that the $n$-fold cup product is insufficient to detect smoothness of the manifold. Contrast this with Donaldson's diagonalisation theorem \cite{donaldson_1987}, which says that the intersection lattice of a $4$-manifold can detect smoothness.

\subsection{Outline of Proofs}
All the proofs are constructive, primarily using connected sums and $1$-surgery. Together these operations allow us to restrict a refinement to a subgroup of $H$ and to combine refinements defined on the same $H$.

By an algebraic result (\namedref{Proposition}{prop:lattice decomposition}), an isotropically refined lattice $(L,\langle,\rangle,H,\mu)$ splits as
\[
    (E \oplus E^*,\langle,\rangle,H,\mu) \oplus (N,\langle,\rangle, 0,0),
\]
where $E \oplus E^*$ is completely determined up to parity and all the arbitrariness of the lattice is concentrated in $N$. Furthermore, $E \oplus E^*$ itself is an orthogonal sum of rank $2$ lattices. Starting from ruled surfaces, we realise each of these rank $2$ summands with its prescribed refinement and combine them to obtain a smooth $4$-manifold $Y$ with refined lattice $(E\oplus E^*,\langle,\rangle,H,\mu)$. On the other hand, Freedman's theorem shows $(N,\langle,\rangle, 0,0)$ is realised by some (topological) $4$-manifold $X_N$, which can even be assumed to be simply connected. (This is the only place where nonsmoothness is introduced.) Then, $Y \# X_N$ realises $(L,\langle,\rangle,H,\mu)$ in \namedref{Theorem}{thm:realising isotropically refined lattices}.

If a unimodular lattice $N$ can be realised by a smooth manifold, for some refinement $(H,\mu)$, then we can use $1$-surgery to kill this refinement and obtain a smooth manifold realising $(N,\langle,\rangle, 0,0)$. For $N \cong p(1) \oplus q(-1)$, we can take $p\mathbb{CP}^2 \# q\overline{\mathbb{CP}}^2$. In the even case, an Enriques surface $E$ realises $U \oplus -E_8$, where $U$ is the hyperbolic lattice. So, $N \cong aU \oplus bE_8$ with $a \geq |b|$ is realised by $|b|E \# (a-|b|)(S^2 \times S^2)$, where we take the opposite orientation on $E$ if $b$ is positive. This gives us the smooth upgrade in \namedref{Theorem}{thm:smoothly realising isotropically refined lattices}.

Lastly, for \namedref{Theorem}{thm:smoothly realising alternating forms}, we can write an alternating $n$-form $\phi \in \bigwedge^n H^*$ as $\phi = \sum_I a_Ie^I$ (in multi-index notation) by choosing a basis $e_1,\dots,e_r$ of $H$ with duals indicated by upper indices. One can easily check that $T^n \# (r-n) S^1 \times S^{n-1}$ realises a basis element $e^I \in  \bigwedge^n H^*$, and connected sums and $1$-surgery can be used to show that realisability is closed under linear combinations.

Sullivan \cite{sullivan_1975} realises the elementary trilinear forms using a Heegaard decomposition of \(T^3\), and obtains additivity by composing the gluing maps. We retain the torus construction in arbitrary dimension and obtain additivity by connected sums and surgery on circles, which have the added benefit of working in higher dimensions.

\subsection*{Acknowledgements}
I am especially grateful to my MPhil supervisor at Adelaide University, Dr David Baraglia, for his guidance throughout this project.

This research was supported by the Commonwealth through an Australian
Government Research Training Program Scholarship
[DOI: \url{https://doi.org/10.82133/C42F-K220}].

This paper was written during my doctoral studies at the University of
Regensburg and was partially supported by the CRC~1785
\emph{Generalised Motivic Methods in Geometry}, funded by the DFG.

\subsection*{AI Declaration}
Generative AI tools were used for editorial assistance and to help shorten some proofs from my thesis~\cite{jethva_2026} for this paper.

\section{Connected Sums and 1-Surgery}\label{sec:Connected Sums and 1-Surgery}
Here, we establish the algebraic consequences of the topological operations we will need. These follow from textbook techniques, and the details are provided in \cite[Sections 4.2 and 4.3]{jethva_2026}, so we shall be more terse here.

\subsection{Connected Sums}
First, we recall that for (connected, closed, oriented) $n$-manifolds $X_1$ and $X_2$, the cohomology ring of the connected sum $X_1 \# X_2$ is given as follows. The groups are
\[H^k(X_1 \# X_2) \cong \begin{cases}
    \mathbb Z, & k = 0 \text{ or } n\\
    H^k(X_1) \oplus H^k(X_2), & 0 < k < n.
\end{cases}\]
Under this identification, the cup product with a degree $0$ element is just scalar multiplication, and for $(a_1,b_1) \in H^k(X_1) \oplus H^k(X_2)$ and $(a_2,b_2) \in H^\ell(X_1) \oplus H^\ell(X_2)$, \[(a_1,b_1) \smile (a_2,b_2) = \begin{cases}
    (a_1 \smile a_2, b_1 \smile b_2) \in H^{k + \ell}(X_1) \oplus H^{k+\ell}(X_2), & 0 < k + \ell < n,\\
    a_1 \smile a_2 + b_1 \smile b_2, & k+\ell = n.
\end{cases}\]

To get some intuition for the formula over $\mathbb Z$, let us consider the case of smooth summands and work with $\mathbb R$ coefficients, where we can represent cohomology classes by differential forms via de Rham's theorem. Let $\omega$ be a closed $k$-form with $k \geq 1$ on one of the summands. By the Poincar\'e lemma, we can write $\omega = d\eta$ for some $(k-1)$-form $\eta$ on a ball slightly larger than the one we remove. Choose a bump function $\chi$ supported in the larger ball and equal to $1$ near the closure of the smaller one. Then, $\omega - d(\chi\eta)$ represents the same class and vanishes near the gluing sphere, so it extends by zero across the other summand. Forms coming from different summands now have disjoint supports, so their wedge product vanishes. When the degrees add to $n$, each surviving term is supported on its own summand, so integrating over $X_1 \# X_2$ gives the sum of the corresponding integrals over $X_1$ and $X_2$.

Restricting to the refined lattice and the $n$-fold cup product in degree $1$, we observe the following.

\begin{proposition}\label{prop:connected sum}
    Let $X_1$ and $X_2$ be connected, closed, oriented $n$-manifolds with $n \geq 2$ and write $H_i \coloneq H^1(X_i)$. Then, $H^1(X_1 \# X_2)$ is naturally identified with $H_1 \oplus H_2$, and under this identification, the following hold.

    \begin{enumerate}
        \item If $\phi_i\colon\bigwedge^n H_i \to\mathbb Z$ is the alternating form of $X_i$, then $X_1 \# X_2$ has alternating form
        \begin{align*}
            \phi_1 \oplus \phi_2\colon \bigwedge\nolimits^n (H_1 \oplus H_2) &\to \mathbb Z,\\
            (a_1,b_1,\dots, a_n,b_n) &\mapsto \phi_1(a_1,\dots, a_n) + \phi_2(b_1,\dots, b_n),
        \end{align*}
        \item If $n=4$ and $(L_i,\langle,\rangle_i,H_i,\mu_i)$ is the refined lattice of $X_i$, then the refined lattice of $X_1 \# X_2$ is their direct sum \[(L_1,\langle,\rangle_1, H_1, \mu_1) \oplus (L_2,\langle,\rangle_2, H_2, \mu_2) \coloneq (L_1 \oplus L_2, \langle,\rangle_1 \oplus \langle,\rangle_2, H_1 \oplus H_2, \mu_1 \oplus \mu_2),\] where
        \begin{align*}
            \langle,\rangle_1 \oplus \langle,\rangle_2\colon \Sym^2(L_1 \oplus L_2) &\to \mathbb Z,\\
            (x_1,y_1,x_2,y_2) &\mapsto \langle x_1,x_2\rangle_1 + \langle y_1,y_2 \rangle_2; \text{ and}\\[1em]
            \mu_1 \oplus \mu_2\colon \bigwedge\nolimits^2 (H_1 \oplus H_2) &\to L_1 \oplus L_2,\\
            (a_1,b_1,a_2,b_2) &\mapsto (\mu_1(a_1,a_2), \mu_2(b_1,b_2)).
        \end{align*}
    \end{enumerate}
\end{proposition}

\subsection{1-Surgery}\label{sec:1-Surgery}
Connected sums give us a way to enlarge the refined lattice while $1$-surgery allows us to shrink the refinement. This pair of operations is particularly useful for the alternating $n$-form, which only sees the degree $1$ data.

Let $X$ be a (connected, closed, oriented) $n$-manifold with $n \geq 3$. Let $H = H^1(X)$. We shall show that any class in $H^*$ may be killed via $1$-surgery.

By the perfect cup product pairing in complementary degrees, \[H^* = (H^1(X))^* \cong H^{n-1}_\tf(X) \cong H_1^\tf(X) \cong \pi_1^{\tf,\ab}(X),\]
where $\tf$ denotes torsion-free quotient and $\ab$ denotes abelianisation. Under this isomorphism, a class $0 \neq \bar \gamma \in H^*$ corresponds to an element $[\gamma] \in \pi_1^{\tf,\ab}(X)$, and hence may be represented by a continuous loop $\gamma\colon S^1 \to X$. The following is \cite[Lemma 3]{lees_1969}.

\begin{lemma}[\citeauthoryear{lees_1969} \cite{lees_1969}]\label{lem:framed embedding of topological manifold}
    Let $X$ be an $n$-manifold, $TX$ its tangent microbundle, and $f\colon S^k \to X$ a continuous map with $2k < n$. If $f^*TX$ is trivial, then there is a framed embedding $\tilde f\colon S^{k} \times D^{n-k} \hookrightarrow X$ whose core $\tilde f|_{S^{k} \times \{0\}}$ is homotopic to $f$.
\end{lemma}
Using \namedref{Lemma}{lem:framed embedding of topological manifold}, we may assume $\gamma$ is an embedding and extends to a framed embedding $\tilde \gamma\colon S^1 \times D^{n-1} \hookrightarrow X$. If $X$ is smooth, we may choose $\gamma$ to be a smooth embedding by general position. Its oriented normal bundle over $S^1$ is trivial, so the smooth tubular neighbourhood theorem gives a smooth framed embedding $\tilde\gamma$.
Hence, we form the surgered manifold \[\hat X = X \setminus \Int(\tilde \gamma(S^1 \times D^{n-1})) \sqcup_{S^1 \times S^{n-2}} (D^2 \times S^{n-2}),\] and compute (the relevant parts of) its cohomology. Let $X' \coloneq X \setminus \Int(\tilde \gamma(S^1 \times D^{n-1}))$ for brevity in later references.

Consider the long exact sequence \[\cdots \to H_1(S^1 \times D^{n-1}) \to H_1(X) \to H_1(X,S^1 \times D^{n-1}) \to 0.\]
The group $H_1(S^1 \times D^{n-1}) = \langle [S^1 \times \{0\}]\rangle \cong \mathbb Z$ and the map $H_1(S^1 \times D^{n-1}) \to H_1(X)$ is given by $[S^1 \times \{0\}] \mapsto [\gamma]$. Since $[\gamma]$ is nontorsion by assumption, this map is injective and we have \[H_1(X,S^1 \times D^{n-1}) \cong \frac{H_1(X)} {\langle [\gamma ] \rangle}.\]
By excision, \[H_1(X,S^1 \times D^{n-1}) \cong H_1(X', S^1 \times S^{n-2}) \cong H_1(\hat X, D^2 \times S^{n-2}).\]
Lastly, consider the long exact sequence
\[\cdots \to H_1(D^2 \times S^{n-2}) \to H_1(\hat X) \to H_1(\hat X, D^2 \times S^{n-2}) \to 0.\]
For $n \geq 4$, the group $H_1(D^2 \times S^{n-2}) = 0$ and thus, \[H_1(\hat X, D^2 \times S^{n-2}) \cong H_1(\hat X).\]
For $n=3$, the core of the new solid torus generates $H_1(D^2 \times S^1) \cong \mathbb Z$ and is homologous in $\hat X$ to a meridian $\alpha$ of the removed solid torus. We claim that some nonzero multiple of $\alpha$ already bounds in the exterior $X'$. Since every $3$-manifold admits a smooth structure~\cite{moise_1952}, we may choose the framed representative $\tilde\gamma$ to be smooth from the outset. As $[\gamma]$ is nontorsion, we can choose a connected, closed, oriented surface $\Sigma$ transverse to $\gamma$ with algebraic intersection number $r = \Sigma \cdot \gamma \neq 0$. Removing a small tubular neighbourhood of $\gamma$ punctures $\Sigma$ once at each intersection point. Each boundary circle of the punctured surface is a meridian, and their signed sum represents $\pm r[\alpha]$ on the boundary torus. Thus $r[\alpha]=0$ in $H_1(X')$ and hence in $H_1(\hat X)$.

Since every homomorphism to $\mathbb Z$ vanishes on torsion, we obtain \[H^1(\hat X) \cong \Ann[\gamma] = \ker \bar \gamma \subseteq H^1(X),\] where $\Ann[\gamma] = \{\alpha \in H^1(X) \mid \langle \alpha, [\gamma] \rangle = 0\}$ is the annihilator of $[\gamma]$ and the equality is made by observing that $\bar \gamma \in (H^1(X))^*$ is given by \[\bar \gamma(\alpha) = \langle \alpha, [\gamma]\rangle.\]

Letting $f_1\colon H^1(\hat X) \overset{\sim}\to \ker \bar \gamma \subseteq H^1(X)$, be the composition of isomorphisms, one can check that the corresponding maps in top degree also yield an isomorphism $f_n\colon  H^n(\hat X) \overset{\sim}\to H^n(X)$. The orientations of $X$ and $\hat X$ agree on the common exterior $X'$, so under excision the images of their fundamental classes in relative homology both correspond to $[X',\partial X']$. By naturality of the evaluation pairing, $\langle f_n(u),[X]\rangle=\langle u,[\hat X]\rangle$ for all $u \in H^n(\hat X)$. Since the constituents of the isomorphisms are inclusion-induced ring homomorphisms, we can identify the alternating form of $\hat X$ as the restriction of the alternating $n$-form of $X$ to $\ker\bar\gamma$.

We now restrict to dimension $n = 4$ to determine the refined lattice of $\hat X$. The long exact sequence of $(X,S^1 \times D^3)$ shows that $H^2(X,S^1 \times D^3) \to H^2(X)$ is surjective, with kernel the cokernel of evaluation on $[\gamma]$. This kernel is finite since $[\gamma]$ is nontorsion. On the surgered side, the core sphere $\{0\} \times S^2$ is homologous to a meridian of $\gamma$, and, as in dimension $3$, a nonzero multiple of this meridian bounds in $X'$. Thus, every class in $H^2(\hat X)$ evaluates trivially on the core sphere, so the long exact sequence of $(\hat X,D^2 \times S^2)$ gives $H^2(\hat X,D^2 \times S^2) \cong H^2(\hat X)$. Excision identifies the two relative groups, giving the desired isomorphism $f_2\colon H_\tf^2(\hat X) \overset{\sim}\to H_\tf^2(X)$. Since $f_4$ preserves evaluation on the fundamental class, $f_2$ also preserves the intersection form.

\begin{proposition}\label{prop:1-surgery}
    Let $X$ be a connected, closed, oriented $n$-manifold, with $n\geq 3$, and let $H = H^1(X)$. Every nonzero $\bar \gamma \in H^*$ can be represented by a framed embedding $\tilde \gamma\colon S^1 \times D^{n-1} \hookrightarrow X$. If $\hat X$ is the manifold obtained by surgery along $\tilde\gamma$, then $H^1(\hat X)$ is naturally identified with $\ker \bar \gamma$, and under this identification the following hold.
    \begin{enumerate}
        \item If $\phi_X\colon\bigwedge^n H\to\mathbb Z$ is the alternating form of $X$, then $\hat X$ has alternating form $\phi_X|_{\ker \bar \gamma}$.
        \item If $n=4$ and $(L,\langle,\rangle,H,\mu)$ is the refined lattice of $X$, then $\hat X$ has refined lattice $(L,\langle,\rangle,\ker \bar \gamma,\mu|_{\ker \bar \gamma})$.
    \end{enumerate}
    If $X$ is smooth, we may choose $\tilde \gamma$ to be smooth, so that $\hat X$ is smooth as well.
\end{proposition}

\subsection{Restriction and Addition}
With these topological calculations at hand, we can prove more general realisability criteria. Namely, we can prove that realisability is stable under restricting the first cohomology group.

\begin{proposition}\label{prop:restriction}
    Given a closed, connected, oriented topological (resp. smooth) \(n\)-manifold \(X\) with \(n\geq 3\) and a subgroup \(H'\subseteq H^1(X)\), there is a closed, connected, oriented topological (resp. smooth) $n$-manifold $Y$ with $H^1(Y)\cong H'$. Under this identification, the following hold.
    \begin{enumerate}
        \item If $\phi_X$ is the alternating form of $X$, then $Y$ has alternating form $\phi_X|_{H'}$.
        \item If $(L,\langle,\rangle,H,\mu)$ is the refined lattice of $X$, then $Y$ has refined lattice $(L,\langle,\rangle,H',\mu|_{H'})$.
    \end{enumerate}
\end{proposition}
\begin{proof}
    Write $H=H^1(X)$ and suppose first that $H'$ is primitive. Choose a complement $C$ so that $H=H'\oplus C$, and let $c_1,\dots,c_s$ be a basis of $C$. Extend the dual basis elements $c^1,\dots,c^s$ by zero on $H'$. Applying \namedref{Proposition}{prop:1-surgery} successively to $c^1,\dots,c^s$, each restricted to the subgroup surviving the preceding surgeries, reduces the first cohomology group to
    \[
        \bigcap_{i=1}^s\ker c^i=H'.
    \]
    At each step the alternating form restricts to the surviving subgroup. In dimension $4$, the intersection lattice is preserved and the refinement map restricts in the same way. This proves both claims when $H'$ is primitive.

    For an arbitrary subgroup $H'\subseteq H$, let $r=\rank H'$ and consider the connected sum \[M\coloneq X\#\bigl(\#^r(S^1\times S^{n-1})\bigr).\] Choosing a basis of $H'$, we identify $H^1(M)\cong H\oplus H'$ via \namedref{Proposition}{prop:connected sum}. Let $p\colon H\oplus H'\to H$ be the first projection. Since $H^1(S^1\times S^{n-1})$ has rank one, the alternating form of each added summand vanishes. Hence, the alternating form of $M$ is
    \[
        \phi_M=p^*\phi_X \coloneq \phi_X\circ\bigwedge\nolimits^n p.
    \]
    If $n=4$, then $H^2(S^1\times S^3)=0$, so the refined lattice of $M$ is $(L,\langle,\rangle,H\oplus H',p^*\mu)$.

    Consider the diagonal embedding $\delta\colon H'\hookrightarrow H\oplus H'$ given by $\delta(a)=(a,a)$. Since
    \[
        H\oplus H'=(H\oplus 0)\oplus\delta(H'),
    \]
    we may apply the primitive case to $\delta(H')$. Let $Y$ be the resulting manifold. Under the identification $H^1(Y)\cong\delta(H')\cong H'$, we have
    \[
        \phi_Y=\delta^*p^*\phi_X=\phi_X|_{H'},
    \]
    since $p\circ\delta$ is the inclusion of $H'$ in $H$. Similarly, if $n=4$, then $\delta^*p^*\mu=\mu|_{H'}$, giving the desired refined lattice. If $X$ is smooth, all connected sums and surgeries may be performed smoothly.
\end{proof}

\begin{corollary}\label{cor:addition}
    Let $X_1,\dots,X_r$ be closed, connected, oriented topological (resp. smooth) $n$-manifolds with $n\geq 3$, and fix identifications $H^1(X_i)\cong H$ with a common free abelian group $H$ of finite rank. Then, there is a closed, connected, oriented topological (resp. smooth) $n$-manifold $Y$ with $H^1(Y)\cong H$. Under this identification, the following hold.
    \begin{enumerate}
        \item If $\phi_i$ is the alternating form of $X_i$, then $Y$ has alternating form $\sum_{i=1}^r\phi_i$.
        \item If $n=4$ and $(L_i,\langle,\rangle_i,H,\mu_i)$ is the refined lattice of $X_i$, then $Y$ has refined lattice
        \[
            \left(\bigoplus_{i=1}^r L_i,\bigoplus_{i=1}^r\langle,\rangle_i,H,(\mu_1,\dots,\mu_r)\right).
        \]
    \end{enumerate}
\end{corollary}
\begin{proof}
    By \namedref{Proposition}{prop:connected sum}, the connected sum $X_1\#\cdots\#X_r$ has first cohomology $H^{\oplus r}$. Applying \namedref{Proposition}{prop:restriction} to the diagonal embedding $\delta\colon H\hookrightarrow H^{\oplus r}$ given by $\delta(a) = (a,\dots,a)$, proves both claims.
\end{proof}

\section{Realising Isotropically Refined Lattices}\label{sec:Realising Isotropically Refined Lattices}
To realise an isotropic refinement, we first choose a decomposition of the lattice adapted to the image of the refinement map. The following is a weak form of \cite[Theorems 3.28 and 3.29]{jethva_2026} that is sufficient for our purposes.

For $\epsilon\in\{0,1\}$, let $V_\epsilon$ denote the lattice $\mathbb Z^2$ with Gram matrix
\[
    \begin{pmatrix}0&1\\1&\epsilon\end{pmatrix}
\]
in the standard basis. Thus, $V_0=U$ is the hyperbolic lattice.
\begin{proposition}\label{prop:lattice decomposition}
    Let $E$ be a primitive isotropic sublattice of rank $k$ in a unimodular lattice $L$, and let $N=E^\perp/E$ with its induced bilinear form. Then $N$ is unimodular, and there is an isometry
    \[
        L\cong U^{\oplus k}\oplus N \qquad\text{or}\qquad L\cong U^{\oplus(k-1)}\oplus V_1\oplus N,
    \]
    where the second possibility requires $k\geq1$. Under this isometry, $E$ is generated by the first standard basis elements in each of the $k$ rank $2$ summands.
\end{proposition}
\begin{proof}
    Since $E$ is primitive, every homomorphism $E\to\mathbb Z$ extends to $L$. Unimodularity of $L$ therefore gives a surjection $L\to E^*$ induced by the pairing $\ell \mapsto \langle -, \ell\rangle|_E$. Choose $f_1,\dots,f_k\in L$ lifting a basis of $E^*$. If one $f_i$ has odd square, add it to each other $f_j$ of odd square. Their images still form a basis of $E^*$, and now at most one $f_i$ has odd square. Let $e_1,\dots,e_k$ be the corresponding dual basis of $E$, so that $\langle e_i,f_j\rangle=\delta_{ij}$.

    Replace each $f_i$ by $f_i- \sum_{j < i}\langle f_i,f_j\rangle e_j$. This makes distinct $f_i$ and $f_j$ orthogonal while preserving all other pairings and the square of $f_i$. Since $(f_i+t e_i)^2=f_i^2+2t$ for any $t \in \mathbb Z$, we may then arrange for each $f_i^2$ to be $0$ or $1$, with at most one equal to $1$. Thus, the rank $2$ summands $\mathbb Z e_i\oplus\mathbb Z f_i$ are mutually orthogonal copies of $U$ or $V_1$, with at most one copy of $V_1$.

    Their orthogonal sum $P$ is unimodular, so $L=P\oplus P^\perp$.   Since $E^\perp\cap P=E$, we have $E^\perp = E\oplus P^\perp$. Thus, $N\cong P^\perp$, which is unimodular as an orthogonal summand of the unimodular lattice $L$.
\end{proof}

We now show that both rank $2$ summands are smoothly realisable with any refinement.
\begin{example}\label{ex:ruled surface}
    Consider a ruled surface $\mathbb{CP}^1 \to \mathbb P(\mathbb C \oplus L) \overset{\pi}\to \Sigma_g$, where $L$ is a line bundle over a genus $g$ compact Riemann surface $\Sigma_g$. Let $X \coloneq \mathbb P(\mathbb C \oplus L)$ and $d \coloneq \deg L$.

    Let $f,s\in H^2(X)$ be the Poincaré duals of a fibre and of the section $\sigma(p) = [(1,0)] \in \pi^{-1}(p)$, respectively.  Since $s$ restricts to a generator of $H^2$ on each fibre, the Leray--Hirsch theorem gives $H^1(X)=\pi^*H^1(\Sigma_g)$ and $H^2(X)=\mathbb Z f\oplus\mathbb Z s$ (see also \cite[Ch.~IV, \S20]{bott_tu_2013}). Since $f$ is the pullback of the Poincaré dual of a point in $\Sigma_g$, for $a,b\in H^1(\Sigma_g)$ we have
    \[
        \pi^*a\smile\pi^*b=\pi^*(a\smile b)=\langle a\smile b,[\Sigma_g]\rangle f.
    \]
    Thus, the cup product in degree $1$ is $\mu=(\omega_g,0)$, where $\omega_g$ is the standard symplectic form on $H^1(\Sigma_g)\cong\mathbb Z^{2g}$.

    Distinct fibres are disjoint, the section meets each fibre once positively, and its normal bundle is $L$. Therefore, $f^2=0$, $f\cdot s=1$, and $s^2=d$.

    Write $d=2k+\epsilon$ with $\epsilon \in \{0,1\}$. In the basis $(f,s-kf)$ the intersection lattice is $V_\epsilon$. Hence, $X$ has refined lattice $(V_\epsilon,\langle,\rangle,\mathbb Z^{2g},(\omega_g,0))$.
\end{example}

\begin{proposition}\label{prop:rank two realisation}
    Every refined lattice $(V_\epsilon,\langle,\rangle,H,\mu)$ is realised by a connected, closed, oriented, smooth $4$-manifold.
\end{proposition}
\begin{proof}
    We first show that $\im\mu$ is isotropic. Suppose the fourfold product is nonzero on some $a_1,a_2,a_3,a_4\in H$. Among the six elements $\mu(a_i,a_j)$ with $i<j$, each pairs nontrivially with the element indexed by the complementary pair and trivially with all the others, by alternation. Their Gram matrix therefore has rank $6$, which is impossible in $V_\epsilon$.

    If $\mu \neq 0$, then $\sat\im\mu$ is a rank $1$ primitive isotropic sublattice. Applying the decomposition in \namedref{Proposition}{prop:lattice decomposition}, we may take its generator to be the first element in a standard basis of $V_\epsilon$. Thus, we may assume the component $\mu_2=0$.

    By the normal form for alternating bilinear forms~\cite[\S~5, n$^\circ$~1, Th\'eor\`eme~1]{bourbaki_2007}, there is a basis $x_1,y_1,\dots,x_r,y_r,\allowbreak z_1,\dots,z_c$ of $H$ in which the only nonzero pairings, up to skew-symmetry, are $\mu_1(x_i,y_i)=d_i$. Choose a symplectic basis $p_1,q_1,\dots,p_{r+c},q_{r+c}$ of $H^1(\Sigma_{r+c})$ with $\omega_{r+c}(p_i,q_j)=\delta_{ij}$. The embedding $\iota\colon H \hookrightarrow H^1(\Sigma_{r+c})$ given by
    \[
        x_i\mapsto p_i,\qquad y_i\mapsto d_iq_i,\qquad z_j\mapsto p_{r+j}
    \]
    satisfies $\iota^*\omega_{r+c}=\mu_1$. Applying \namedref{Proposition}{prop:restriction} to the ruled surface in \namedref{Example}{ex:ruled surface} with base $\Sigma_{r+c}$ and $\deg L=\epsilon$ therefore yields a smooth realisation of $\mu=(\mu_1,0)$.
\end{proof}

We can now realise all isotropically refined lattices.
\getkeytheorem{main realising isotropically refined lattices}
\begin{proof}
    Let $(L,\langle,\rangle,H,\mu)$ be an isotropically refined lattice. Set $E=\sat\im\mu$ and $N=E^\perp/E$. By \namedref{Proposition}{prop:lattice decomposition}, we may write
    \[
        L\cong V_{\epsilon_1}\oplus\cdots\oplus V_{\epsilon_k}\oplus N,
    \]
    for $\epsilon_i \in \{0,1\}$, and $E$ is generated by the first basis vector of each $V_{\epsilon_i}$. Since $\im\mu\subseteq E$, we have $\mu=(\mu_1,\dots,\mu_k,0)$ in this decomposition.

    By \namedref{Proposition}{prop:rank two realisation}, each $(V_{\epsilon_i},\langle,\rangle_i,H,\mu_i)$ is smoothly realisable. Applying \namedref{Corollary}{cor:addition} gives a smooth $4$-manifold $Y$ realising their orthogonal sum with refinement $(\mu_1,\dots,\mu_k)$ on $H$. If $k=0$, take $Y=\#^{\rank H}(S^1\times S^3)$, with $Y=S^4$ when $H=0$.

    By Freedman's theorem~\cite[Theorem~1.5]{Freedman_1982}, there is a simply connected, closed, oriented topological $4$-manifold $X_N$ with intersection lattice $N$. Since $H^1(X_N)=0$, it follows from \namedref{Proposition}{prop:connected sum} that $Y\#X_N$ realises $(L,\langle,\rangle,H,\mu)$.
\end{proof}

The only place where we may lose smoothness in the preceding proof is in the choice of $X_N$. We may upgrade to a smooth result if there exists a smooth $4$-manifold $X_N$ with $H^1(X_N)=0$ and intersection lattice $N$. By applying \namedref{Proposition}{prop:restriction} to the trivial subgroup, the problem reduces to finding a smooth $4$-manifold with intersection lattice $N$.

If $N$ is definite, Donaldson's diagonalisation theorem~\cite{donaldson_1987} tells us that smooth realisability requires $N$ to be diagonalisable, i.e. $N\cong r(1)$ or $N\cong r(-1)$. In this case, we can take $\#^r\mathbb{CP}^2$ or $\#^r\overline{\mathbb{CP}}^2$.

The Hasse--Minkowski classification of indefinite unimodular lattices~\cite[Chapter~V, \S2.2]{serre_1973} says that if $N$ is indefinite, then $N\cong p(1)\oplus q(-1)$ if $N$ is odd and $N\cong aU\oplus bE_8$ if $N$ is even.

In the indefinite odd case, we once again take $\bigl(\#^p\mathbb{CP}^2\bigr)\#\bigl(\#^q\overline{\mathbb{CP}}^2\bigr)$.

In the indefinite even case, suppose $a\geq |b|$. An Enriques surface has vanishing first cohomology and intersection lattice $U\oplus(-E_8)$~\cite[Proposition~1.5.1]{cossec_dolgachev_liedtke_2025}. So, we may take the connected sum of $|b|$ Enriques surfaces and $a-|b|$ copies of $S^2\times S^2$, reversing the orientations of the Enriques surfaces if $b>0$.

If the connected sum is empty, take $X_N=S^4$. In each case, $Y\#X_N$ gives the required smooth realisation. We have therefore proved the following.

\getkeytheorem{main smoothly realising isotropically refined lattices}

\begin{remark}
    The inequality $a\geq |b|$ in part~(b) is conjecturally also necessary for the smooth realisation of $N$ itself. This is Lee and Li's $10/8$-conjecture~\cite{lee_li_2001} in the non-spin case. In the spin case, Furuta's $10/8$-theorem~\cite{furuta_2001} gives $a\geq |b|+1$ for indefinite $N$, while Matsumoto's $11/8$-conjecture~\cite{matsumoto_1982} predicts $a\geq \frac32|b|$. Both conjectural bounds are attained by the Enriques surface and the K3 surface, respectively.
\end{remark}

One might hope to do better by choosing a primitive isotropic sublattice $F$ larger than $E=\sat\im\mu$ in the preceding construction. However, applying \namedref{Proposition}{prop:lattice decomposition} to the primitive isotropic sublattice $F/E\subseteq N$ shows that $N$ is an orthogonal sum of $F^\perp/F$ and copies of $U$ and $V_1$. Since both $U$ and $V_1$ are smoothly realisable, smooth realisability of $F^\perp/F$ implies that of $N$. Thus, we gain nothing by enlarging $E$ (see also \cite[Section~5.4.3]{jethva_2026}). Hence, assuming Lee and Li's $10/8$-conjecture, this is the best we can do with this method.

\section{Realising Alternating Forms}\label{sec:Realising Alternating Forms}

\getkeytheorem{main smoothly realising alternating forms}

\begin{proof}
    Let $r=\rank H$. If $\phi=0$, take $\#^r(S^1\times S^{n-1})$, with $S^n$ when $r=0$. We may therefore assume that $\phi\neq 0$, so $r\geq n$. Choose a basis $e_1,\dots,e_r$ of $H$ with dual basis $e^1,\dots,e^r$, and consider $X=T^n\#\bigl(\#^{r-n}(S^1\times S^{n-1})\bigr)$. Given $I=(i_1,\dots,i_n)$ with $1\leq i_1<\cdots<i_n\leq r$, identify $H^1(X)$ with $H$ by sending the generators represented by circle factors of $T^n$ to $e_{i_1},\dots,e_{i_n}$ and the generators from the other summands to the remaining basis elements. The product of the generators of $H^1(T^n)$ evaluates to $1$ on $[T^n]$, and mixed products vanish by \namedref{Proposition}{prop:connected sum}. Thus, the alternating form of $X$ under this identification is
    \[
        e^I \coloneq e^{i_1}\wedge\cdots\wedge e^{i_n}.
    \]

    Write $\phi=\sum_I a_I e^I$. Reversing the orientation of $X$ changes $e^I$ to $-e^I$. For each $a_I\neq 0$, take $|a_I|$ copies of $X$ with the identification above, reversing their orientations if $a_I<0$. Then, \namedref{Corollary}{cor:addition} gives a smooth realisation of their sum $\phi$.
\end{proof}

Formulated another way, \namedref{Theorem}{thm:smoothly realising alternating forms} tells us that the $n$-fold cup product functor
\[\begin{tikzcd}
    {\mathbf{Diff}_n^{\mathrm{op}}} & {\mathbf{AF}_n}
    \arrow[two heads, from=1-1, to=1-2]
\end{tikzcd}\]
from the category of connected, closed, oriented, smooth $n$-manifolds with degree $1$ maps to the category of free abelian groups of finite rank equipped with alternating $n$-forms with form-preserving maps, is essentially surjective for $n \geq 3$.

The ubiquity of alternating forms across mathematics thus compels us to ask the following question.
\begin{question}
    Can we study alternating forms via smooth manifolds?
\end{question}

\printbibliography

@article{matsumoto_1982,
    title = {On the bounding genus of homology {$3$}-spheres},
    author = {Matsumoto, Yukio},
    year = {1982},
    month = {8},
    journal = {Journal of the Faculty of Science, the University of Tokyo. Sect. 1 A, Mathematics},
    publisher = {University of Tokyo},
    volume = {29},
    number = {2},
    pages = {287–318}
}

@article{furuta_2001,
    title = {Monopole equation and the {$11/8$}-conjecture},
    author = {Furuta, Mikio},
    year = {2001},
    month = {1},
    journal = {Mathematical Research Letters},
    publisher = {International Press of Boston},
    volume = {8},
    number = {3},
    pages = {279–291},
    doi = {10.4310/mrl.2001.v8.n3.a5}
}

@article{sullivan_1975,
    title = {On the intersection ring of compact three manifolds},
    author = {Sullivan, Dennis},
    year = {1975},
    month = {8},
    journal = {Topology},
    volume = {14},
    number = {3},
    pages = {275–277},
    doi = {10.1016/0040-9383(75)90009-9}
}

@book{bourbaki_2007,
    title = {Alg\`{e}bre},
    author = {Bourbaki, N},
    year = {2007},
    month = {5},
    publisher = {Springer Berlin},
    address = {Heidelberg},
    isbn = {9783540353393},
    doi = {10.1007/978-3-540-35339-3},
    edition = {1},
    subtitle = {Chapitre 9}
}

@article{Freedman_1982,
    title = {The topology of four-dimensional manifolds},
    author = {Freedman, Michael Hartley},
    year = {1982},
    month = {1},
    journal = {Journal of Differential Geometry},
    publisher = {International Press of Boston},
    volume = {17},
    number = {3},
    issn = {0022-040X},
    doi = {10.4310/jdg/1214437136}
}

@book{serre_1973,
    title = {A Course in Arithmetic},
    author = {Serre, Jean-Pierre},
    year = {1973},
    month = {1},
    journal = {Springer eBooks},
    publisher = {Springer},
    address = {New York},
    doi = {10.1007/978-1-4684-9884-4}
}

@article{donaldson_1987,
    title = {The orientation of Yang-Mills moduli spaces and 4-manifold topology},
    author = {Donaldson, Simon},
    year = {1987},
    month = {1},
    journal = {Journal of Differential Geometry},
    publisher = {Lehigh University},
    volume = {26},
    number = {3},
    doi = {10.4310/jdg/1214441485}
}

@book{bott_tu_2013,
    title = {Differential Forms in Algebraic Topology},
    author = {Bott, Raoul and Tu, Loring W},
    year = {2013},
    publisher = {Springer Science \& Business Media},
    isbn = {9781475739510}
}

@article{moise_1952,
    title = {Affine Structures in 3-Manifolds: V. The Triangulation Theorem and Hauptvermutung},
    author = {Moise, Edwin E},
    year = {1952},
    journal = {Annals of Mathematics},
    publisher = {Princeton University},
    volume = {56},
    number = {1},
    pages = {96–114},
    doi = {10.2307/1969769}
}

@book{cossec_dolgachev_liedtke_2025,
    title = {Enriques Surfaces I},
    author = {Cossec, Fran\c{c}ois and Dolgachev, Igor and Liedtke, Christian},
    year = {2025},
    publisher = {Springer Nature Singapore},
    address = {Singapore},
    doi = {10.1007/978-981-96-1214-7},
    edition = {2}
}

@article{lee_li_2001,
    title = {Intersection forms of non-spin four manifolds},
    author = {Lee, Ronnie and Li, Tian-Jun},
    year = {2001},
    journal = {Mathematische Annalen},
    publisher = {Springer Science and Business Media LLC},
    volume = {319},
    number = {2},
    pages = {311–318},
    doi = {10.1007/pl00004436}
}

@phdthesis{jethva_2026,
    title = {Cohomology Rings of Topological and Smooth 4-Manifolds},
    author = {Jethva, Paawan},
    year = {2026},
    School = {Adelaide University},
    type = {Master's Thesis}
}

@article{lees_1969,
    title = {Immersions and Surgeries of Topological Manifolds},
    author = {Lees, J. Alexander},
    year = {1969},
    journal = {Bulletin of the American Mathematical Society},
    volume = {75},
    number = {3},
    pages = {529--534},
    doi = {10.1090/s0002-9904-1969-12231-7}
}

\end{document}